\documentclass[11pt,a4paper]{article}
\usepackage[T1]{fontenc}
\usepackage{lmodern}
\usepackage{amsmath,amssymb,amsthm}
\usepackage{graphicx}
\usepackage[margin=26mm]{geometry}
\usepackage{xcolor}
\definecolor{linkblue}{RGB}{0,72,109}
\usepackage[colorlinks=true,allcolors=linkblue,bookmarksnumbered=true]{hyperref}
\hypersetup{pdftitle={Nonuniqueness in planar inverse obstacle scattering for a single
incident plane wave},pdfauthor={Peijie Yin},pdfsubject={Inverse acoustic scattering}}
\newtheorem{theorem}{Theorem}
\newtheorem{proposition}{Proposition}
\newcommand{\cc}{\Subset}
\title{\LARGE\bfseries Nonuniqueness in planar inverse obstacle scattering for a single incident plane wave}
\author{Peijie Yin\\[2pt]\small SenseDynamics.ai}
\date{}
\begin{document}
\maketitle
\begin{abstract}
For every prescribed positive wavenumber and incident direction, we construct
two distinct sound-soft obstacles in the plane whose total fields for the
same unit plane wave agree throughout their common exterior. Each obstacle
consists of a central domain and the same finite family of disjoint disks.
The central domains have nested real-analytic boundaries, and both exteriors
are connected. We first deform two nodal circles of a Bessel wave into exact
zero curves for a perturbed local field. A Fourier estimate at the full width
of a conformal annulus gives a bounded inverse for the linearized boundary
map after one real equation is removed. Conservation of flux supplies that
equation. We then synthesize the local field with passive disks and control
the multiple scattering by an oscillatory sum estimate and a contraction.
Every component can be chosen individually nonresonant. We also prove that
each realizable far-field pattern has finitely many preimages in this class,
although their number has no uniform bound.
\end{abstract}

\section*{Introduction and main results}
\addcontentsline{toc}{section}{Introduction and main results}

Can the complex far field of a single plane wave determine a sound-soft
obstacle? The data specify the total field in the unbounded region common to
any two candidates. The difficulty is to decide which closed curves in the
zero set of that field form the physical boundary. We construct an exterior
field for which two different choices give admissible obstacles.

Let \(D\subset\mathbb R^2\) be a nonempty finite union of bounded Jordan domains with
pairwise disjoint closures and regular real-analytic boundaries. Call these obstacles
admissible. Given \(k_0>0\) and \(d_0\in S^1\), let \(E_D=\mathbb R^2\setminus\overline
D\). The total field \(U_D=e^{ik_0 d_0\cdot x}+s_D\) satisfies
\[
(\Delta+k_0^2)U_D=0\quad\text{in }E_D,\qquad U_D|_{\partial D}=0.
\]
The scattered field satisfies the uniform Sommerfeld radiation condition \(\sqrt
r(\partial_r-ik_0)s_D(r\omega)\to0\). We refer to the complex coefficient in
\(s_D(r\omega)=e^{ik_0r}r^{-1/2}(F_D(\omega)+o(1))\) as the far-field pattern, with the
remainder uniform in \(\omega\in S^1\). Equality of fields in a neighborhood of infinity
implies equality of far-field patterns under any common normalization.

\begin{theorem}\label{thm:main}
For each \(k_0>0\) and \(d_0\in S^1\), there exist bounded Jordan domains
\(H\cc O\) with regular real-analytic boundaries and a nonempty finite union
\(B\) of open disks with pairwise disjoint closures, at positive distance
from \(\overline O\), such that the obstacles
\[
 D_-=B\sqcup H,\qquad D_+=B\sqcup O
\]
satisfy
\[
 U_{D_-}=U_{D_+}\quad\text{in }E_{D_+},
 \qquad F_{D_-}(\omega)=F_{D_+}(\omega)\quad(\omega\in S^1).
\]
Both exteriors are connected. The two experiments have the same incident
wave \(e^{ik_0d_0\cdot x}\).
\end{theorem}

Here \(H\cc O\) means that \(\overline H\) is a compact subset of \(O\).
We have \(D_-\subsetneq D_+\) and
\(\overline{D_-}\subsetneq\overline{D_+}\). The disks are shared, so
\(\overline{D_-}\) is not contained in the open set \(D_+\).
The examples leave open the question for a single connected obstacle.

\paragraph{Why a second boundary is possible.}
In the classical uniqueness argument, different illuminations supply
independent Dirichlet eigenfunctions on a bounded difference region
\cite[Section~2]{CKreview}. Geometry alone can also imply uniqueness.
For instance, Alessandrini and Rondi proved a single-measurement theorem
for sound-soft polyhedral scatterers \cite{AR,ARcorr}. Size restrictions
provide another route to uniqueness. For the planar problem, see
Gintides \cite{Gintides} on the use of the Faber--Krahn inequality and
Carpio, Johansson and Rap\'un \cite[Theorem~1]{CJR} on multiple obstacles.
Our configurations have no prescribed enclosing radius. In the
construction below a single complex field supplies two independent real eigenfunctions
on the shell \(O\setminus\overline H\). The shell must admit the right
eigenvalue, and its eigenfunction must match the exterior normal derivative
on \(\partial O\). We arrange both requirements by constructing the field
and the two walls together.

\begin{figure}[htbp]
\centering
\includegraphics[width=.91\linewidth]{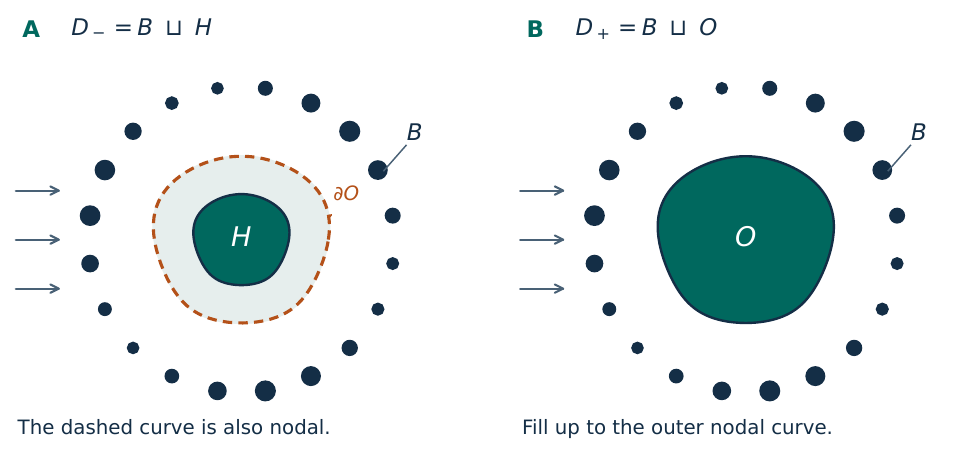}
\caption{In the left configuration the total field also vanishes on the
dashed curve. Filling the region up to that curve gives the right
configuration and leaves the exterior field unchanged. The shapes,
number of disks, radii and distances are schematic.}
\label{fig:geometry}
\end{figure}

\paragraph{Construction.}
At unit wavenumber, the wave \(J_1(r)e^{i\theta}\) vanishes on two
consecutive circles. With the inner circle held fixed, a perturbation of
the incident field need not preserve even one additional nodal arc.
Instead we let both curves move. Section~1 solves for the two curves as
a function of the local incident field. The main difficulty is that an
angular mode of order \(n\) decays exponentially on passing from one
circle to the other. We prove the precise compensating estimate for the
trace on the second curve. Losing any fixed positive amount of the
exponential weight would invalidate the inverse estimate.

Section~2 uses the radii of distant passive disks to select the first
angular mode from the prescribed plane wave. They produce a close
approximation on a fixed ball. The inner obstacle scatters back to the
disks, so their output still depends on the wall we seek. Section~3
solves this feedback equation and proves Theorem~\ref{thm:main} with a
finite array and exact boundary values. Section~4 explains the resulting
Cauchy data on the shell.

\begin{theorem}\label{thm:strong}
In Theorem~\ref{thm:main} one can choose all disks to have the same radius
and arrange that \(k_0^2\) is not a Dirichlet eigenvalue of any individual
component of either obstacle. On the intervening shell it occupies exactly the second and third positions in the Dirichlet spectrum, counted with multiplicity.
For the pair so obtained at the specified wavenumber, the prescribed
direction is the only plane-wave direction giving equal far fields.
\end{theorem}

\begin{theorem}\label{thm:number}
At fixed \(k_0,d_0\), every realizable complex far-field pattern has only
finitely many preimages among the admissible obstacles. There is an
integer \(m_0\) such that, for each integer \(q\ge1\), some pattern has at
least \(2^q\) distinct preimages with exactly \(qm_0\) components each.
\end{theorem}

Sections~5--7 prove Theorem~\ref{thm:strong}, including the distinction
between plane waves and incident fields with square-integrable angular
densities. Section~8 proves Theorem~\ref{thm:number} and gives a sharp
spectral bound for finite families. Section~9 gives an alternative
choice of disk radii. The proof of Theorem~\ref{thm:main} is independent
of these refinements.

\paragraph{Conventions.}
Write \(e_x=(1,0)\). Choose \(Q\in SO(2)\) such that \(Qe_x=d_0\), and use \(X=k_0 Q^T x\)
to normalize to \(k=1,\ d=e_x\). Hereafter we use \(X\in\mathbb R^2\simeq\mathbb C\), the
incident wave \(p(X)=e^{iX_1}\), the outgoing functions \(H_n=H_n^{(1)}\), and the
fundamental solution \(G(X,Y)=iH_0(|X-Y|)/4\). The angular Fourier convention is \(f=\sum
f_n e^{in\theta}\) with the normalized measure \(d\theta/(2\pi)\). Real analyticity in
parameters is understood in the sense of real Banach spaces. On the circle, \(H^s\) is
defined using the weight \(\langle n\rangle^s\). For the self-interaction of the disks, we
switch to the kernel \(H_0\) and the average over the source angle, with all coefficients
recomputed under this convention.
We use the standard exterior Dirichlet theory, including Rellich's lemma
and the Green representation, as in \cite{CKbook}. Specific
special-function identities are linked to \cite{DLMF} where used.

\section{Two nodal boundaries for a local incident field}

Let \(j_{\nu,l}\) denote the \(l\)-th positive zero of \(J_\nu\). Set \(a=j_{1,1},\ b=j_{1,2},\ L=\log(b/a),\ T=2L,\ A=ae^T\). Write
\[
v_0(X)=J_1(|X|)e^{i\arg X},\qquad
\mathcal V=\{v\in L^2(B_{4A}):(\Delta+1)v=0\text{ distributionally}\},
\]
where \(v_0(0)=0\) and \(\mathcal V\) is a closed subspace of \(L^2(B_{4A})\). Fix an integer \(s\ge6\). Let \(\mathcal X\) be given by
\[
g(\xi)=\sum_{n\in\mathbb Z} g_ne^{n\xi},\quad g_0\in\mathbb R,\qquad
\sum_n \langle n\rangle^{2s}(1+e^{2nT})|g_n|^2<\infty
\]
with \(\langle n\rangle=(1+n^2)^{1/2}\). Define
\[
P_g(\xi)=ae^\xi(1+g(\xi)),\quad \xi=x+i\theta,\quad 0\le x\le T,
\]
whose endpoint traces are both in \(H^s\) and which is holomorphic in the interior. On a
small ball, \(P_g\) is an orientation-preserving conformal embedding from the cylinder
into a planar annulus. In fact, the displacement relative to \(ae^\xi\) has a small
\(C^1\) norm, and can be extended radially at both ends by multiplying the endpoint
displacements by smooth cutoffs toward the origin and outward to obtain a displacement on
the whole plane with Lipschitz constant less than 1, vanishing near \(2A\). The identity
plus the displacement is a bi-Lipschitz homeomorphism. Equality of first derivatives is
unnecessary at the cutoff junctions. Denote the domains enclosed by
\(P_g(i\theta),P_g(L+i\theta)\) as \(H_g,O_g\) respectively, so that \(\overline
H_g\subset O_g\mathrel{\subset\!\subset} B_{2A}\).

For \(v\in\mathcal V\), denote by \(s_g[v]\) the exterior outgoing solution with inner
boundary value \(-v|_{\partial H_g}\). In \(B_{4A}\setminus\overline H_g\), write
\(U=v+s_g[v]\) and \(V(x,\theta)=U(P_g(x+i\theta))\). There is no need to regard \(v\) as
an outgoing or incident solution on the whole plane.

\begin{proposition}[Local selection of two walls]\label{prop:local} Within a fixed small
neighborhood of \(v_0\), there exists a unique small \(g=\mathcal G(v)\) such that
\(V(L,\cdot)=0\). The map \(\mathcal G\) is real analytic with \(\mathcal G(v_0)=0\). If
\(v\) is also regular on a larger concentric ball, then both the inner and outer
boundaries are real analytic.
\end{proposition}
We prove Proposition~\ref{prop:local} in four steps.

\subsection{Analytic dependence and the second endpoint trace}

Pull back the physical exterior problem on the fixed annulus \(a<|X|<2A\). The Fourier
modes of the exterior outgoing Dirichlet-to-Neumann map on the outer circle are
\(\lambda_n=H'_n(2A)/H_n(2A)\). By the Wronskian, \(\Im\lambda_n>0\). Nicholson's integral
gives \(\Re\lambda_n<0\), while large-order asymptotics and recurrence relations yield
\(\lambda_n=O(1+|n|)\). On the space \(H^1\) with zero inner trace, the base-point weak
form
\[
\int(\nabla u\cdot\nabla\bar\varphi-u\bar\varphi)-\langle\Lambda u,\bar\varphi\rangle_{\partial B_{2A}}
\]
becomes coercive after adding \(2\int u\bar\varphi\), and the removed term is compact. Any
element in the kernel has zero outer trace by taking the imaginary part, and consequently
vanishes identically by its zero outer normal derivative and the mode-by-mode ODEs. By the
Riesz representation theorem, the bounded coercive form obtained after adding this term
yields an operator with closed range and trivial adjoint kernel. Compactness follows from
the compact embedding \(H^1\hookrightarrow L^2\) on the bounded annulus, and the Fredholm
alternative for compact perturbations then yields a bounded inverse for the original form.
The pairing on the outer circle is the \(H^{-1/2},H^{1/2}\) duality, and the angular
Fourier mode outgoing quotients arise from the unique exterior extension via
\(H_n(r)/H_n(2A)\) outside the disk. For large positive orders,
\(H_n'/H_n=H_{n-1}/H_n-n/r\) with the first term being \(O(1/n)\), and the quotients for
negative orders are identical. The sign of the real part follows by direct differentiation
of the positive Nicholson kernel in Section~1.3, while the imaginary part is \(2/(\pi r
|H_n(r)|^2)>0\).

The extension outside the disk can first be taken over finitely many modes. For any fixed
\(R'>r_0=2A\), on \(r_0\le r\le R'\), the mode \(u_n=f_nH_{|n|}(r)/H_{|n|}(r_0)\)
satisfies
\[
|u_n|+(1+|n|)^{-1}|u'_n|\le C_{R'}|f_n|(r_0/r)^{|n|}.
\]
Here the modulus bound refers to the normalized quotient \(|H_n(r)/H_n(r_0)|\le 1\). Both
this bound and the sign of the real part of the logarithmic derivative also follow
directly from Nicholson's integral. To verify the uniformity of the bound above, the
\href{https://dlmf.nist.gov/10.2.E2}{power series} for \(J_n\) gives
\(J_n(r)=(r/2)^n(1+O_{R'}(1/n))/n!\). For sufficiently large \(n\), using the Wronskian
and the \href{https://dlmf.nist.gov/10.6.E2}{recurrence} we write
\[
Y_n/J_n-Y_{n-1}/J_{n-1}=-2/(\pi r J_n J_{n-1}).
\]
Denote this difference by \(\delta_n\). Since
\(\left|\delta_{n-1}/\delta_n\right|=|J_n/J_{n-2}|=O_{R'}(n^{-2})\), summing from a fixed
large order makes the final term uniformly dominant. This yields
\(H_n(r)=-(i/\pi)(n-1)!(2/r)^n(1+O_{R'}(1/n))\), and the derivative recurrence then gives
the desired bound. Because \(\int_{r_0}^{R'}(r_0/r)^{2|n|}dr\le C_{R'}/(1+|n|)\), the
extension of \(f\in H^{1/2}\) converges in \(H^1\) on each such outer annulus, and the
normal derivative trace converges in \(H^{-1/2}\). Passing to the limit in both traces
within the exterior Green representation of the finite sums yields the sum of compactly
supported outgoing single- and double-layer potentials, which satisfies the Sommerfeld
condition.

Taking the scattered field as the unknown, we first apply a fixed bounded lifting to the
inner trace \(-v\circ P_g(i\cdot)\). Let \(B_g\) be the Jacobian matrix of the
bi-Lipschitz map above, so that the gradient coefficient matrix is \((\det
B_g)B_g^{-1}B_g^{-T}\) and the mass coefficient is \(\det B_g\). They depend
real-analytically on \(g\) with values in \(L^\infty\), while the outer boundary remains
fixed. The perturbative inverse is given by a Neumann series. This step also applies at
\(J_1(a)=0\).

Here and below, we use the uniform control of the pointwise values and derivatives of
\(v\) in \(B_{3A}\) by \(\|v\|_{\mathcal V}\). For instance, choosing a fixed circle
between \(3A\) and \(4A\), interior elliptic estimates control the Cauchy data on this
circle, and we apply the Green representation inside it. The kernel is real analytic at
observation points away from the source circle, with uniform geometric Taylor bounds.
Consequently, substituting \(P_g\) near the base state for the observation point yields a
map that is bounded and linear in \(v\) and real analytic in \(g\), whether valued in
\(H^1\) on the cylinder or in \(H^s\) on a fixed latitude circle. Specifically, taking at
most \(s\) tangential derivatives of the Taylor coefficients on the compact base-state
image introduces only a fixed polynomial factor in the order, which is absorbed into a
slightly larger geometric constant before applying the Sobolev algebra property. The
dependence of the scattered field is obtained after pulling back, without ever assuming
differentiability of Sobolev compositions with moving inverse maps. Thus \(V\) is real
analytic with values in \(H^1\) on the cylinder, and
\[
V(0)=0,\qquad -(\partial_x^2+\partial_\theta^2)V=C_g V,\qquad C_g=|P'_g|^2.
\]

At the outer endpoint \(Z=V(T,\cdot)\), full \(H^s\) control is required, as the standard
trace from \(H^1\) is insufficient. From the equation above, \(V_x(0)\) is a real-analytic
weak normal derivative trace in \(H^{-1/2}\), taken in the direction of increasing \(x\).
For a given \(\psi\in H^{1/2}\), choose \(\Psi\in H^1\) with inner trace \(\psi\) and zero
outer trace. In bilinear notation,
\[
\langle V_x(0),\psi\rangle=
-\int_{(0,T)\times\mathbb T}
(\nabla V\cdot\nabla\Psi-C_g V\Psi)\,dx\,d\theta,
\]
where the minus sign on the right-hand side comes from the outward normal \(-\partial_x\)
at the inner boundary of the cylinder. The equation ensures independence from the choice
of lifting. The lifting may be chosen mode by mode as \(\psi_n e^{-|n|x}\) multiplied by a
cutoff vanishing near the other end, and integrating mode by mode gives boundedness. Since
\(\partial_{\nu_{H_g}}U\,ds=V_x(0,\psi)d\psi\), combining the interior representation for
\(v\) with the outgoing representation gives
\begin{equation}
s_g[v](X)=-\int_0^{2\pi}G(X,P_g(i\psi))V_x(0,\psi)\,d\psi,\qquad X\notin\overline H_g,
\end{equation}
which is understood as a weak pairing with the normal pointing out of the inner obstacle.
One may first apply the exterior representation to the scattered field and then add the
vanishing Green integral of the interior regular solution \(v\) evaluated at exterior
observation points, so \(v\) does not need to be defined outside the ball. For
\(X=P_g(T+i\theta)\), the two curves lie at a positive distance, and the kernel takes
values real-analytically in the mixed space \(H_\theta^s H_\psi^1\). This follows from the
two-point Taylor expansion across the compactly separated base-state curves together with
algebra estimates in each variable separately. Hence \(Z\in H^s\) depends
real-analytically on the data. Similarly, physical derivatives of any fixed finite order
may be taken on \(x=L\). Furthermore, (1) implies that, uniformly on a small ball of
shapes,
\begin{equation}
\sup_{|X|\ge R-1}(|s_g[v](X)|+|\nabla s_g[v](X)|)
\le C R^{-1/2}\|v\|_{\mathcal V},\quad R\gg1.
\end{equation}
The same bound holds for the first shape differential upon multiplying the right-hand side
by the norm of the shape increment. Source and observation derivatives of any fixed finite
order applied to the far-zone Hankel kernel remain \(O(R^{-1/2})\), which suffices to
control the pairing and its derivatives.

\subsection{Exact bandwidth at the midpoint}

Let \(d(x)=\min(x,T-x)\). For functions with continuous mode coefficients, we introduce the norm
\[
\|f\|_{\mathcal B_q}^2=\sum_n\langle n\rangle^{2q}
\left(\sup_{0\le x\le T} e^{|n|d(x)} |f_n(x)|\right)^2.
\]
The resulting space is a Banach algebra when \(q>1/2\). After applying the exponential
weight mode by mode, products are majorized by the convolution of two nonnegative
sequences. Boundedness follows from \(\langle j+l\rangle^q\le C_q(\langle
j\rangle^q+\langle l\rangle^q)\), \(\ell_q^2\hookrightarrow\ell^1\), and Young's
inequality. Because each Fourier mode of \(P_g\) grows or decays exponentially in a single
direction, we have \(P_g\in\mathcal B_s,\ P'_g\in\mathcal B_{s-1}\), so \(C_g\) maps
real-analytically into \(\mathcal B_{s-1}\), while \(C_0=a^2e^{2x}\) has no angular
dependence.

Fix a sufficiently large integer \(K\). The low-mode part \(V_<\) is taken directly as the
projection of the physical solution onto \(|n|\le K\), and by \(H^1_x\hookrightarrow C_x\)
it is real analytic in \(\mathcal B_s\). Let \(G_>\) on \(|n|>K\) be the zero-Dirichlet
inverse of \(-\partial_x^2+n^2\) at both endpoints, and zero on the remaining modes. Its
positive kernel does not exceed \(e^{-|n||x-y|}/(2|n|)\). By \(|d(x)-d(y)|\le|x-y|\), the
weighted integral operator on each mode has norm at most \(T/(2|n|)\). Consequently
\(G_>:\mathcal B_{s-1}\to\mathcal B_s\) is uniformly bounded, and
\[
\|G_>C_0\|_{\mathcal B_s\to\mathcal B_s}
\le T\sup C_0/(2(K+1)).
\]
We first choose \(K\) large enough that the right-hand side is less than \(1/4\), and then
take the ball of shapes small enough that \(\|G_>(C_g-C_0)\|_{\mathcal B_s\to\mathcal
B_s}<1/4\). The high-mode harmonic lifting \(E_>Z\) of the outer endpoint data has
multiplier satisfying \(\sinh(|n|x)/\sinh(|n|T)\le e^{-|n|(T-x)}\). Therefore
\begin{equation}
W=E_>Z+G_>\{C_g(V_<+W)\}
\end{equation}
has a unique solution in \(\mathcal B_s\) depending real-analytically on the data. The
physical high-mode part also satisfies (3) in unweighted \(L^2\). The difference between
the two high-mode solutions satisfies a fixed-point equation for the unweighted operator,
whose operator norm is at most \(\|C_g\|_\infty/(K+1)^2<1\). Thus the two coincide in
unweighted \(L^2\). Since both the \(H_x^1\) representative and the \(\mathcal B_s\)
representative of each mode are continuous, equality extends to every \(x\), including
\(x=L\). There is no need to assume invertibility of the Dirichlet operator on the entire
artificial annulus. Since \(d(L)=L\),
\begin{equation}
\mathcal F(g,v)= e^{-i\theta}V(L,\theta)/J'_1(b)
\quad\text{is real analytic into}\quad
\mathcal Y=\ell^2(\langle n\rangle^{2s}e^{2L|n|}),
\end{equation}
where a fixed frequency shift is bounded on this space. The proof uses only the equation on the real cylinder.

\subsection{A real-linear inverse and a scalar remainder}

Let \(\Pi\) remove only the imaginary part of the zero mode. At \((0,v_0)\) the scattered
field vanishes identically. Still denoting the shape increment by \(g\), set
\(h=\operatorname{Re} g(i\theta),\ l=\operatorname{Re} g(L+i\theta)\). Since the angular
derivatives vanish on both boundaries at the base state, the linearized Dirichlet value of
the scattered field on the inner boundary is \(-aJ_1'(a)h e^{i\theta}\). When
differentiating the pulled-back scattering equation, the variation of the coefficients
multiplies the zero base-state solution, leaving no volume term. The motion of the outer
boundary itself contributes an additional \(b l\). Writing the output variation with the
partial derivative \(D_g\mathcal F\), we have
\begin{equation}
\delta\mathcal F_n=b l_n-C R_{|1+n|}h_n,\qquad
C=aJ'_1(a)/J'_1(b),\qquad R_j=H_j(b)/H_j(a).
\end{equation}
For each \(n>0\), set \(x_n=\bar g_{-n},\ y_n=e^{2nL}g_n\). Then
\(2(h_n,e^{nL}l_n)=(x_n+e^{-2nL}y_n,x_n+y_n)\), and this transformation and its inverse
are uniformly bounded. Using \((h_n,e^{nL}l_n)\) as input coordinates, order the output as
\(e^{nL}(\delta\mathcal F_n,\overline{\delta\mathcal F_{-n}})\). The two rows of the
matrix are \((-C e^{nL}R_{n+1},b),(-C e^{nL}\bar R_{n-1},b)\).

The key to verifying invertibility is the inequality \(|R_{j+1}|<|R_j|\). By
\href{https://dlmf.nist.gov/10.9.E30}{Nicholson's integral}, \(|R_j|^2\) is the
expectation of \(K_0(2b\sinh t)/K_0(2a\sinh t)\) with respect to a density proportional to
\(K_0(2a\sinh t)\cosh(2jt)\). By \href{https://dlmf.nist.gov/10.32.E9}{the integral for
\(K_\nu\) }, we have \(q(x)=xK_1(x)/K_0(x)>x\), and the differential equation gives
\(q'=(q^2-x^2)/x>0\). Thus the integrand ratio is strictly decreasing, whereas the ratio
of adjacent densities is strictly increasing. Indeed, if \(d\mu_j\) denotes the normalized
density, \(f\) the integrand ratio and \(g=d\mu_{j+1}/d\mu_j\), then
\[
 |R_{j+1}|^2-|R_j|^2
 =\frac12\iint(f(t)-f(u))(g(t)-g(u))\,d\mu_j(t)d\mu_j(u)<0.
\]
 By \href{https://dlmf.nist.gov/10.19.E2}{the large-order asymptotics for fixed positive
argument}, \(e^{nL} R_{n\pm1}\to e^{\mp L}\). The first entries of the two rows differ by
a quantity uniformly bounded away from zero, so the matrices and their inverses are
uniformly bounded. For the zero mode, \(h_0=l_0=g_0\) is real. By
\href{https://dlmf.nist.gov/10.5.E2}{the Wronskian}, \(R_1=Y_1(b)/Y_1(a)=C/b\) is real,
\(\delta\mathcal F_0=b(1-R_1^2)g_0\), and \(|R_1|<1\) follows from the same
positive-kernel integral. As a separate check at mode zero, Bessel's equation gives
\[
 b^2J_1'(b)^2-a^2J_1'(a)^2=2\int_a^b rJ_1(r)^2\,dr>0 .
\]
Hence \(D_g(\Pi\mathcal F):\mathcal X\to\Pi\mathcal Y\) is a bounded real isomorphism.

To see that this local inversion involves no additional compatibility condition, set
\(D=D_g(\Pi\mathcal F)(0,v_0)\). The real-analytic map \(g\mapsto g-D^{-1}\Pi\mathcal
F(g,v)\) has zero shape derivative at the base point. On a sufficiently small closed ball
and a corresponding neighborhood of the background, it maps the ball into itself with
shape derivative norm at most \(1/2\). Since the real-analytic power series remains
convergent on a smaller ball in the complexification of the real Banach space, the same
contraction iteration converges locally uniformly, and Morera's theorem via line integrals
shows that the limit is analytic. This provides the required analytic implicit function
theorem. Thus there is a unique small solution \(g=\mathcal G(v)\), leaving only
\(\mathcal F=i c\) with \(c\in\mathbb R\). Applying Green's identity in \(0<x<L\), where
the inner boundary trace vanishes and the potential is real, gives
\[
0=\Im\int_0^{2\pi}\overline{V(L,\theta)}\,V_x(L,\theta)d\theta
=-cJ'_1(b)\Re\int_0^{2\pi}e^{-i\theta}V_x(L,\theta)d\theta.
\]
At the base state, the real part on the right-hand side equals \(2\pi bJ'_1(b)\ne0\),
which remains nonzero in a small neighborhood by continuity, and hence \(c=0\). This step
uses only the local background and the inner boundary, without assuming any boundary
condition on the outer boundary.

\subsection{Analyticity of the inner boundary}

For a fixed regular background \(v\) that extends regularly to a larger ball, define
\(v_\alpha(X)=e^{i\alpha}v(e^{-i\alpha}X)\). It is real analytic in \(\mathcal V\) for
small real \(\alpha\), as follows from uniform real-analytic derivative bounds on the
compact inner ball. Rotational covariance and uniqueness of the small solution yield
\[
\mathcal G(v_\alpha)(\xi)=\mathcal G(v)(\xi-i\alpha),
\]
where shifting the argument preserves the normalization \(g_0\in\mathbb R\) and rotation
leaves the norm on the small ball unchanged. By the real analyticity of the left-hand
side, the \(j\)-th derivative of the translated curve at zero satisfies a norm bound \(C
j! r^{-j}\) for some \(r>0\). Differentiating mode by mode gives \((-in)^j g_n\), so that
\(\|(|n|^j g_n)_n\|_{\mathcal X}\le C j!r^{-j}\). For \(0<\epsilon<r\), multiplying by
\(\epsilon^j/j!\) and summing over the order yields an additional weight
\(e^{\epsilon|n|}\). Consequently, the inner endpoint is also a real-analytic regular
curve. Here we fix only the final effective background, without requiring the rotated
background to solve the same small-disk feedback equation. The rotation is used solely to
verify the regularity of the fixed background and requires no additional observations.

\section{Synthesizing the local field with finitely many small disks}

Choose \(M>1\), first fixing \(M\) and then taking the integer \(N\) sufficiently large.
Constants for balls of fixed radius may depend on \(A\), and never depend on \(N\). Write
\(e(\theta)=(\cos\theta,\sin\theta)\), and set
\[
R=N/5,\quad \theta_j=2\pi j/N,\quad e_j=e(\theta_j),
\quad y_j=R e_j,\quad 0\le j<N ,
\]

\begin{equation}
h_j=2+\cos(\theta_j-R\cos\theta_j),\qquad
\rho_j=\exp[-\pi N/(2M\sqrt R\,h_j)],\qquad
\rho=\max_j\rho_j\le \exp(-c\sqrt N/M),
\end{equation}
where \(1\le h_j\le3\) and the minimum distance between centers tends to \(2\pi/5\).
Setting \(B_N=\bigsqcup_j B_{\rho_j}(y_j)\), for large \(N\) we have \(\rho<1/4\), and the
closed disks are pairwise disjoint and all lie outside \(\overline B_{5A}\).

\subsection{Interaction matrix}

Let \(\mathbf A_N\) denote the matrix with zero diagonal and off-diagonal entries \(H_0(|y_j-y_l|)\). Then
\begin{equation}
\|\mathbf A_N\|_{\ell^2\to\ell^2}\le C N^{1/3}.
\end{equation}
Since it is circulant, its norm is the maximum modulus of the quantities
\[
\sum_{l=1}^{N-1} H_0(d_l)e^{-2\pi i m l/N},\qquad d_l=2R\sin(\pi l/N).
\]
Take the first half of the circle, while the second half follows similarly by \(l\mapsto
N-l\). Here \(d_l\asymp l\), and the \href{https://dlmf.nist.gov/10.17.E5}{Hankel
asymptotics} give \(H_0(d)=\gamma e^{id}/\sqrt d+O(d^{-3/2})\) with
\(\gamma=\sqrt{2/\pi}e^{-i\pi/4}\). The sum of the remainders is bounded. For \(l\le
N^{2/3}\), summing absolute values yields \(O(N^{1/3})\). The remaining indices are
partitioned into dyadic blocks \(P\le l<2P,\ l\le N/2\). The forward difference of the
phase \(\varphi_l=d_l-2\pi m l/N\) is monotone with bounded total variation, and the
modulus of the second forward difference is \(4d_{l+1}\sin^2(\pi/(2N))\asymp P/N^2\). Set
\(\eta=\sqrt P/N\). The number of terms whose forward difference has distance from
\(2\pi\mathbb Z\) at most \(\eta\) is at most \(C(1+\eta N^2/P)\). The remaining terms are
partitioned into a bounded number of subintervals, on which we apply summation by parts
via
\[
e^{i\varphi_l}=(e^{i\varphi_{l+1}}-e^{i\varphi_l})/(e^{i(\varphi_{l+1}-\varphi_l)}-1).
\]
The supremum norm and total variation of the reciprocal denominator are \(O(1/\eta)\),
because its real part is constant and its imaginary part is monotone on each subinterval.
The unweighted sum over any subinterval is \(O(N/\sqrt P)\). A further summation by parts
against the monotone amplitude \(d_l^{-1/2}\) yields \(O(N/P)\). Summing over the dyadic
blocks gives (7), with a constant uniform in the Fourier mode \(m\).

\subsection{Exact boundary equations including all angular Fourier modes}

On the \(j\)-th circle we write \(Y_j(t)=y_j+\rho_j e^{it}\). Given \(f\) on each
\(B_{1/4}(y_j)\), set \(D_f=\max_j\|f\|_{C^1(\overline{B_{1/4}(y_j)})}\). We seek the
scattering correction in the form
\begin{equation}
W_N[f](X)=\sum_j\int H_0(|X-Y_j(t)|)\mu_j(t)\,\frac{dt}{2\pi},
\qquad (\mathsf S\mu)_j=W_N[f](Y_j(\cdot))=-f(Y_j(\cdot)).
\end{equation}
Let \(\mathbf b\) be the angular mean and \(\boldsymbol\sigma\) the residual density.
Vector norms are taken in \(\ell^2_N\) with norm \((N^{-1}\sum_j |b_j|^2)^{1/2}\) for
scalar entries and the analogous norm for vector entries. The operator \(\mathsf S\) maps
\(\ell^2_N(L^2)\) to \(\ell^2_N(H^1)\). Let \(\mathsf P\) be the angular-mean projection
and \(\mathsf Q=I-\mathsf P\), so that
\[
\mathsf S=\mathsf D+\mathbf A_N\mathsf P+\mathsf E,\qquad
\|\mathsf E\|\le C N\rho,
\]
where \(\mathsf D\) is the exact self-interaction of each disk. The inter-disk kernels
have bounded values and first derivatives at points separated by a uniform positive lower
bound, and the error in replacing the kernel by its center value, together with its
derivative with respect to the observation angle, is \(O(\rho)\), so blockwise summation
gives the stated bound. The self-interaction is a convolution and preserves both
projections. By the \href{https://dlmf.nist.gov/10.8.E2}{small-argument expansion of
\(Y_0\)}, \(H_0(t)=1+(2i/\pi)(\log(t/2)+\gamma_{\rm E})+O(t^2(1+|\log t|))\) with
remainder derivative \(O(t(1+|\log t|))\). Substituting \(t=\rho_j|1-e^{iu}|\) and
subtracting the constant term and \((2i/\pi)\log|1-e^{iu}|\) leaves a residual kernel with
\(H^1\) norm \(O(\rho_j^2(1+|\log\rho_j|))\), since \(u\log|u|\in L^2_{\rm loc}\). The
multiplier on the constant Fourier mode is
\[
d_j=-i N/(M\sqrt R\,h_j)+O(1),\qquad d_j^{-1}=iM\sqrt R\,h_j/N+O_M(N^{-1}).
\]
The principal kernel multiplier on the mean-zero part is \(-i/(\pi |n|)\) (obtained from
\(\log|1-re^{iu}|\) as \(r\uparrow1\)), which is an isomorphism from mean-zero \(L^2\) to
mean-zero \(H^1\). Since the residual convolution is small, we obtain \(\mathsf
D^{-1}\mathsf P=O_M(N^{-1/2})\) and \(\mathsf D^{-1}\mathsf Q=O(1)\).

From (7) we have \(\|\mathsf D^{-1}(\mathbf A_N\mathsf P+\mathsf E)\| \le C_M
N^{-1/6}+CN\rho<1/2\). On the right-hand side, the difference between \(f(Y_j(\cdot))\)
and \(f(y_j)\) in the \(H^1\) norm is at most \(C\rho D_f\), whence \(\|\mu\|\le C_M
N^{-1/2}D_f\). Projecting the equation onto the nonconstant Fourier modes and using the
preconditioned leading-order estimate for the mean gives
\begin{equation}
\|\boldsymbol\sigma\|\le C_M \sqrt N\,\rho D_f,\qquad
\left\|\mathbf b+iM\sqrt R\,(h_j f(y_j))_j/N\right\|
\le C_M N^{-2/3} D_f.
\end{equation}
For clarity, projection by \(\mathsf Q\) gives
\(\|\boldsymbol\sigma\|\le C(\rho D_f+N\rho\|\mu\|)\), since the interaction of the means
is constant on each target circle. In the projected mean equation, the interaction term
after inversion is bounded by
\(C_M N^{-1/2}N^{1/3}\|\mu\|\). It contributes \(O_M(N^{-2/3}D_f)\). The remainder from
the diagonal inverse is \(O_M(N^{-1}D_f)\), and the terms containing \(\rho\) decay faster
than either bound. Because the single-layer potential has a continuous trace and is
outgoing, (8) provides the exact exterior correction for the disk array. No microdisk
Fourier modes are truncated, and no multiple scattering is neglected.

\textbf{Trace normalization.} Fix a finite \(N\). For density \(\mu_j\) in (8), replacing
angular probability measure and \(H_0\) by arclength and \(iH_0/4\) gives density
\(-2i\mu_j/(\pi\rho_j)\). Under radial approach to a circle, each nonconstant Fourier
coefficient of the logarithmic kernel is \(O(1/|n|)\) times the ratio of the smaller to
the larger radius raised to \(|n|\). For \(L^2\) densities, dominated convergence in the
weighted square sum gives an \(H^1\) trace, hence continuous boundary values. The smoother
remainder and interactions across positive distances admit direct limits. No uniform bound
in \(N\) on the arclength densities is required.

\subsection{Focusing term}

On the fixed ball \(\overline B_{5A}\), each derivative of fixed order with respect to the
observation variable of the kernel in (8) is uniformly \(O(R^{-1/2})\), so the operator
norm from the density to \(C^j\) on this ball is bounded by \(C_j N/\sqrt R\). Set \(K_N
f=W_N[f]|_{B_{4A}}\). By (9),
\[
\|K_N f\|_{\mathcal V}\le C_M D_f.
\]
Using \(H_0(|X-y_j|)=\gamma R^{-1/2}e^{iR}e^{-ie_j\cdot X}+O_A(R^{-3/2})\), the additional
error in replacing the disk boundary by its center is \(O_A(\rho/\sqrt R)\). Consequently,
\begin{equation}
K_N p=-i M\gamma e^{iR}\frac{1}{N}\sum_j
h_j e^{iR\cos\theta_j}e^{-ie_j\cdot X}+O_{M,A}(N^{-1/6}).
\end{equation}
The angular weight expands as
\(2e^{iR\cos\theta}+\tfrac12e^{i\theta}+\tfrac12e^{-i\theta}e^{2iR\cos\theta}\). After
multiplying the three periodic entire functions by \(e^{-ie(\theta)\cdot X}\), we estimate
their Fourier coefficients along \(\Im\theta=\pm1\), finding that the difference between
the discrete mean and the integral mean is uniformly \(O_A(e^{-N+2R\sinh 1}/(1-e^{-N}))\)
on the fixed ball. This quantity is exponentially small and generally nonzero. The
integral means of the two rapidly oscillating terms are \(O_A(R^{-1/2})\), as seen
directly from their zero- and first-order Bessel representations in the real vector \(qR
e_x-X\) for \(q=1,2\). By the \href{https://dlmf.nist.gov/10.12}{Jacobi--Anger expansion},
\(\int e^{i\theta} e^{-ie(\theta)\cdot X}d\theta/(2\pi)=-i v_0(X)\). Setting
\(\lambda=-M\gamma e^{iR}/2\ne0\), we obtain
\begin{equation}
v_{\rm free}=(p+K_Np)/\lambda,\qquad
\|v_{\rm free}-v_0\|_{\mathcal V}\le C_A/M+C_{M,A}N^{-1/6},
\end{equation}
where the two factors of \(-i\) produce the minus sign. The background is generated passively from a single incident wave and scattering by the physical disks.

\section{Exact feedback and physical solution}

On the small shape ball of Section~1, define
\[
T_g v=K_N(s_g[v]|_{\cup_j B_{1/4}(y_j)}).
\]
By (2) and (9), both the operator norm from \(\mathcal V\) to itself and the norm of its
first shape derivative are \(O_M(R^{-1/2})\). Both the angular mean and the nonconstant
angular Fourier modes are solved exactly here via (8). The operator \(T_g\) is
complex-linear in the background variable. The constants depend only on the chosen small
ball and the fixed \(M\), and the input near the microdisks uses only the central
scattered field, without any need to extend \(v\) to those disks. For sufficiently large
\(N\), set
\begin{equation}
v(g)=(I-T_g)^{-1}v_{\rm free},\qquad g=\mathcal G(v(g)).
\end{equation}
Within the implicit-function-theorem neighborhood, we first choose a closed shape ball,
and then a background ball that \(\mathcal G\) maps into the half-radius shape ball and on
which its derivative has norm at most \(C_*\). Denote the background radius by \(\delta\).
First fix \(M\) sufficiently large so that the first term in (11) is less than
\(\delta/4\), and then choose a sufficiently large \textbf{finite} \(N\) so that the
remainder in (11) is less than \(\delta/4\) while
\(\tau=\sup_g\max(\|T_g\|,\|D_gT_g\|)<1/2\) is small enough to satisfy
\[
2\tau(\|v_0\|_{\mathcal V}+\delta)<\delta/4,\qquad
4 C_*\tau(\|v_0\|_{\mathcal V}+\delta)<1/2.
\]
The first inequality controls \(\|v(g)-v_{\rm free}\|\), so the shape map sends the closed
ball into itself. From \(D_g v=(I-T_g)^{-1}(D_gT_g)v\) it follows that the Lipschitz
constant of the shape map in (12) is less than \(1/2\). The Banach fixed-point theorem
then yields an exact solution \(g_*,v_*\). The function \(v_*\) is regular in \(B_{5A}\),
being a linear combination of the plane wave and single-layer potentials on the distant
disks. Freezing this background and applying Section~1.4 shows that
\(H=H_{g_*},O=O_{g_*}\) are analytic domains meeting all requirements.

Set
\[
s_c=\lambda s_{g_*}[v_*],\qquad
W=W_N[p+s_c],\qquad U=p+s_c+W.
\]
Using (12) and the complex linearity of \(W_N\), we have on \(B_{4A}\) that
\[
\lambda v_*=p+K_Np+\lambda K_Ns_{g_*}[v_*]=p+W.
\]
For regular solutions, equality in \(L^2\) implies pointwise equality. Hence \(U\)
vanishes identically on \(\partial H,\partial O\). On the boundary of each microdisk, (8)
directly gives \(U=0\). In \(\mathbb R^2\setminus\overline{B_N\sqcup H}\), \(U\) solves
the Helmholtz equation, and \(U-p=s_c+W\) is a finite outgoing sum satisfying the
Sommerfeld radiation condition. It is the unique total field for the first sound-soft
obstacle, and its restriction to \(\mathbb R^2\setminus\overline{B_N\sqcup O}\) is the
unique total field for the second sound-soft obstacle. The two scattered fields agree
pointwise in the common exterior, so their far-field patterns are identical. Their central
domains differ, and within either obstacle all component closures are pairwise disjoint.
The complement of finitely many positively separated closed Jordan domains is connected,
as any polygonal path joining two exterior points can be rerouted around disjoint outer
collars of the domains one by one, replacing the segment from first entry to last exit at
each step. The inner and outer central domains have strictly different areas and cannot be
identified by any rigid motion. Rescaling by \(x=QX/k_0\) restores the prescribed
wavenumber and incident direction. If \(S\) denotes the normalized scattered field and we
set \(r=|x|, R'=k_0r\), then the physical outgoing remainder
\(\sqrt{r}(\partial_r-ik_0)S(k_0 Q^T x)= \sqrt{k_0}\sqrt{R'}(\partial_{R'}-i)S(R' Q^T
x/r)\) tends to zero uniformly. This proves Theorem~\ref{thm:main} for the original
incident wave.

\section{Shell spectrum and normal-derivative matching}

In the shell \(O\setminus\overline H\), the total field for the smaller obstacle restricts
to a Dirichlet eigenfunction, whose exterior normal derivative trace on \(\partial O\)
coincides with that of the solution for the larger obstacle, since the two functions agree
outside that boundary. Its real and imaginary parts are linearly independent. Otherwise, a
nontrivial real linear combination would vanish in the shell and hence, by unique
continuation, throughout the connected exterior of the smaller obstacle. If
\(a_0\operatorname{Re} U+b_0\operatorname{Im} U=0\), we let \(X_1=0,\ X_2\to+\infty\) and
then \(X_1=\pi/2,\ X_2\to+\infty\). In both limits the scattering corrections vanish,
yielding \(a_0=0\) from the first and \(b_0=0\) from the second. Thus the spectral
multiplicity of the shell is at least two. Let \(Q_{d_0}\) denote the exterior normal
derivative trace on the outer central boundary for the larger obstacle, and let \(Y\) be
the space of corresponding normal derivative traces on the outer boundary of Dirichlet
eigenfunctions vanishing on all boundary components of the shell. Taking \(B=B_N\) and
\(e=U_{D_-}|_{O\setminus\overline H}\), our construction provides an explicit witness for
\(Q_{d_0}\in Y\). The normal derivative data of the interior shell eigenfunction match the
true exterior field, a property stronger than the mere existence of an interior shell
resonance.

\paragraph{Analytic inputs and scope.} The foundational inputs are standard exterior
Dirichlet outgoing uniqueness, the Green representation, elliptic regularity, and unique
continuation. The trace and compact embedding properties on bounded Lipschitz domains
needed on the fixed annulus also follow from cylindrical Fourier truncation, where the
\(L^2\) tail of high Fourier modes is uniformly controlled by the first angular derivative
bound and finitely many modes form a bounded set in \(H^1\) on a bounded interval. For
each mode \(w_n\) we apply \(|w_n(0)|^2\le T^{-1}\|w_n\|_2^2+2\|w_n\|_2\|w'_n\|_2\),
multiply by \(\langle n\rangle\), and sum to obtain the \(H^{1/2}\) trace, with the other
endpoint treated similarly. All references for special properties of Bessel functions used
in the main proof are cited where invoked. The Nicholson and modified Bessel integral
representations are used only for positive real arguments and real integer orders,
large-argument asymptotics of fixed order are used only for \(H_0\) and the fixed orders
arising from finitely many differentiations, and large-order asymptotics for fixed
positive argument are used only in Sections 1.1 and 1.3. The simplicity of the positive
zeros of \(J_1\) follows from initial-value uniqueness for the second-order ODE.

Limits are used solely to select a single finite configuration. The microdisk radii remain
strictly positive, and local regular modes are used only to construct the inverse map. The
two obstacles coincide completely on every shared disk, while their central boundaries are
disjoint. Consequently, this example leaves open the uniqueness question when shared
components are disallowed or when the obstacle is required to be connected.

\section{A sparse array of equal disks}

We now prove the refinements in Theorem~\ref{thm:strong}. The design in
Section~2 uses a fixed focusing strength and then a large array. Here it
is convenient to vary both parameters. Keep the definitions of
\(\theta_j,e_j,y_j\) from Section~2, with the new value of \(R\) below.
Replace (6) by
\begin{equation}
\begin{gathered}
 R=N^{3/2},\qquad \beta=\sqrt R/N=N^{-1/4},\qquad M=N^{1/12},\\
 \rho=\exp[-\pi/(6M\beta)]=\exp[-\pi N^{1/6}/6],
\end{gathered}
\end{equation}
where each slot may either be empty or hold a disk of radius \(\rho\). Vector norms for
all subsystems are normalized by the total number of slots \(N\), with empty slots padded
by zeros. Below we first prove oscillatory bounds for the full set of slots, from which
any subset follows by orthogonal compression.

\subsection{Two oscillatory sums}

Consider a real phase on an integer interval of length at most \(P\) whose first forward
difference is monotone, with the modulus of the second forward difference lying between
\(c\lambda\) and \(C\lambda\) for \(0<\lambda<1\). The range of the first forward
difference meets the \(\sqrt\lambda\) neighborhoods of integer multiples of \(2\pi\) at
most \(O(1+P\lambda)\) times, and each such neighborhood contains \(O(1+1/\sqrt\lambda)\)
terms. The remaining indices are partitioned into segments according to the adjacent gaps
between neighborhoods into which the first forward difference falls, splitting the segment
even when a single step jumps across an entire neighborhood. Performing the telescoping
summation of Section~2.1 on each segment shows that both the supremum and the total
variation of the reciprocal difference are \(O(1/\sqrt\lambda)\). Consequently, the
exponential sum over any subinterval is bounded by
\begin{equation}
C'(P\sqrt\lambda+1/\sqrt\lambda),
\end{equation}
and when a slowly varying amplitude is included, summation by parts multiplies this bound by the sum of the supremum and the total variation of the amplitude.

\textbf{Circulant matrix.} Let \(\mathbf A_N\) have off-diagonal entries
\(H_0(|y_j-y_l|)\) and zero diagonal entries. On the half-circle \(1\le l\le N/2\), the
chord length satisfies \(s_l=2R\sin(\pi l/N)\asymp Rl/N\). The absolute sum of the Hankel
asymptotic remainder is \(O((N/R)^{3/2})\). The absolute sum of the principal term for
\(l\le\sqrt N\) is \(O(\sqrt{N/R}\,N^{1/4})=O(1)\). Partitioning the remaining indices
into dyadic blocks \(l\asymp P\ge\sqrt N\), the second forward difference of the principal
phase \(s_l-2\pi m l/N\) has modulus \(\asymp RP/N^3\), independent of the Fourier mode
index. By (14) and the monotonicity of the amplitude, each dyadic block is bounded by
\[
C\sqrt{\frac{N}{RP}}\left(P\sqrt{\frac{RP}{N^3}}+
\sqrt{\frac{N^3}{RP}}\right)
= C\left(\frac PN+\frac{\sqrt N}{P}\right),
\]
and summing each of the two terms over the dyadic blocks yields a bounded total. By
symmetry on the other half-circle, unitary diagonalization of the circulant matrix gives
\(\|\mathbf A_N\|\le C\). Near-grazing Fourier modes are included in this estimate.

\textbf{Fast discrete averages.} For \(q=1,2\), we have
\begin{equation}
\frac1N\sum_j e^{iqR\cos\theta_j}a(\theta_j,X)=O(N^{-1/4})
\end{equation}
provided only that \(a\) and its first angular derivative are uniformly bounded on the
fixed ball. Removing a block of slots of width \(2\sqrt N\) around each of \(N/4,3N/4\)
contributes \(O(N^{-1/2})\) in absolute value. Partitioning the remaining indices into
dyadic blocks according to the distance \(\asymp P\) to the nearest of the two centers,
and treating the left and right sides separately, we have
\(\Delta^2(qR\cos\theta_j)=-4qR\sin^2(\pi/N)\cos\theta_{j+1}\), so that (14) still
applies. The unnormalized sum over all blocks is at most \(C(\sqrt R+\sqrt{N^3/(R\sqrt
N)})=O(N^{3/4})\), which yields (15). This step makes no assumption that \(2R<N\). The
amplitudes used below consist of \(e^{-ie(\theta)\cdot X}\) multiplied by a fixed
trigonometric polynomial.

\subsection{Selecting the occupied sites}

Set \(h_j=2+\cos(\theta_j-R\cos\theta_j)\). Within the direct sum of the complex Hilbert
space and the real line \(L^2(B_{4A})\oplus\mathbb R\) equipped with the real inner
product, define
\[
Z_j=(e^{iR\cos\theta_j}e^{-ie(\theta_j)\cdot X},1),
\]
and choose \(\chi_j\in\{0,1\}\) independently with probability \(h_j/3\) of taking the value 1. Since
\begin{equation}
\mathbb E\left\|\frac1N\sum_j(3\chi_j-h_j)Z_j\right\|^2
=\frac1{N^2}\sum_j h_j(3-h_j)\|Z_j\|^2
\le \frac{9(|B_{4A}|+1)}{4N},
\end{equation}
we may fix a site selection achieving this bound. Alternatively, one may deterministically
add each of the two candidate increments to the current partial sum one term at a time and
select the one with the smaller norm, choosing 0 in the event of a tie, which yields the
same deterministic bound because the conditional expectation of the squared norm equals
the previous squared norm plus the variance of the current term. Using (15) and the last
coordinate shows that the number of retained slots is \(n_N=(2/3+O(N^{-1/4}))N\). The
distance between adjacent slots is \(2R\sin(\pi/N)\sim 2\pi\sqrt N\), and the total
perimeter of the peripheral disk array is at most \(2\pi N\rho\to0\). Once chosen, the
site selection remains fixed for all subsequent shapes.

\subsection{Scattering estimates for the sparse array}

On the constant Fourier mode, the exact single-layer convolution equals
\(-i/(3M\beta)+O(1)\), with inverse \(3iM\beta+O((M\beta)^2)\). The inverse on the
zero-mean subspace is uniformly bounded, and the inter-disk multiple scattering error has
norm at most \(CN\rho\). Because \(\|\mathbf A_N\|\) is bounded, the preconditioned
perturbation is \(O(M\beta+N\rho)=O(N^{-1/6})\) uniformly across all site selections.
Re-estimating the projection equations (8)--(9) without assuming uniformity in any
constant carrying the subscript \(M\), we find that for any input with bounded \(D_f\)
near the disks,
\begin{equation}
\|\mu\|\le C M\beta D_f,\qquad
\|\mathbf b+3iM\beta(\chi_j f(y_j))_j\|
\le C(M\beta)^2D_f,\qquad
\|\boldsymbol\sigma\|\le C(\rho+N\rho M\beta)D_f,
\end{equation}
where the mean error is bounded by
\(CM\beta(\rho D_f+(1+N\rho)\|\mu\|)+C(M\beta)^2D_f\) and the zero-mean error by \(C(\rho
D_f+N\rho\|\mu\|)\). Here every polynomial multiple of \(\rho\) is smaller than any
negative power. Since the operator norm to the central fixed ball is \(O(N/\sqrt
R)=O(1/\beta)\), we obtain \(\|K_N f\|_{\mathcal V}\le C M D_f\). Set \(\lambda=-M\gamma
e^{iR}/2\). After dividing by \(\lambda\), the constant-mode error is \(O(M\beta)\), the
errors from nonzero angular Fourier modes and center-point substitution are
superpolynomially small, and the far-zone kernel expansion error is \(O(R^{-1})\). By
(16), the site-selection error is \(O(N^{-1/2})\). Expanding the angular weight as in
Section~2.3, bounding the fast terms via (15), and using the first-derivative bound to
estimate the discrepancy between the non-oscillatory discrete mean and the integral by
\(O_A(1/N)\), we obtain
\begin{equation}
K_N p/\lambda=v_0+O_{\mathcal V}(N^{-1/6}),\qquad
\sup_g(\|T_g\|+\|D_gT_g\|)\le C M R^{-1/2}=O(N^{-2/3}),
\end{equation}
so that for every sufficiently large finite \(N\), we can use the contraction and the
exact field construction of Section~3. Writing \(\epsilon=|\lambda|^{-1}\asymp N^{-1/12},\
\zeta_N=|\lambda|/\lambda\), we arrive at
\begin{equation}
v_*=v_0+\epsilon\zeta_N p+O_{\mathcal V}(\epsilon^2),
\quad
g_*=\epsilon\,(D\mathcal G)_{v_0}[\zeta_N p]+O_{\mathcal X}(\epsilon^2),
\end{equation}
without requiring the phase to converge to a single limit.

\section{Nonresonance of the individual components}

\subsection{The second Fourier mode of the boundary displacement}

For \(|\zeta|=1\), set \(g=(D\mathcal G)_{v_0}[\zeta p]\), \(h=\operatorname{Re}
g(i\theta)\), and \(l=\operatorname{Re} g(L+i\theta)\). Here we study Fourier mode \(2\),
while only a first-order shape derivative is taken. By the Jacobi--Anger expansion and
(5), the Fourier mode of order \(n\) of the output induced by the incident increment is
\[
\frac{\zeta i^{|n+1|}}{J'_1(b)}
(J_{|n+1|}(b)-R_{|n+1|} J_{|n+1|}(a)),
\]
which vanishes for \(n=0,-2\). The term for \(n=2\) is nonzero because if it vanished,
\(J_3\) and \(H_3\) would be linearly dependent at both endpoints, producing a nontrivial
angular-order 3 circular wave on \(a<r<b\) satisfying Dirichlet conditions at both
endpoints. Since angular order 1 has \(J_1\) as its first radial mode without interior
zeros at eigenvalue 1, the radial Rayleigh quotient for angular order 3 is strictly larger
by at least \(8/b^2\), which makes this impossible. Consequently, \(h_0=l_0=0\) and
\begin{equation}
b l_2-C R_3 h_2=i\zeta(J_3(b)-R_3J_3(a))/J_1'(b),\qquad
l_2=R_1^2 h_2,
\end{equation}
so the moduli of the second Fourier modes of both boundary displacements have positive
lower bounds independent of \(\zeta\). In particular both boundaries move to first order.

\subsection{Splitting of the double eigenvalue in each central domain}

Take \(r_0=a\) or \(b\) and denote the corresponding perturbed central domain by \(D_N\).
If infinitely many \(N\) yielded a Dirichlet eigenvalue 1 on the corresponding central
domain, we could choose \(L^2\)-normalized eigenfunctions \(u_N\) and pass to a
subsequence along which \(\zeta_N\to\zeta\). Extending the boundary displacement radially
into the fixed disk via a smooth cutoff, the pullback map converges to the identity in
\(W^{1,\infty}\), and the Dirichlet energy provides weak compactness in \(H^1_0\) and
strong compactness in \(L^2\). The limit of the weak formulation is a nontrivial
eigenfunction on the disk. We now verify directly that the limit function must take the
form \(J_1(r)(c_+e^{i\theta}+c_-e^{-i\theta})\).

For \(0<x\le2\), the alternating series gives \(2J_1(x)/x\ge 1-x^2/8\). Taking the first
five terms of the series at 4 as an upper bound yields
\(J_1(4)/2\le1-2+4/3-4/9+4/45=-1/45\). Thus \(2<a<4\). Since the first eigenvalue of the
annulus in angular order 1 is 1, the sine trial function in Section~6.3 together with the
positivity of the potential gives \(\pi<b-a\le4\pi/\sqrt{13}\), whence \(5<b<8\). At
\(r=a,b\) we have \(J_0(r)=J'_1(r)\ne0\). Angular modes in the disk with \(n\ge r\) are
ruled out by the angular potential \(n^2/x^2>1\). For the remaining modes, the Bessel
recurrence relations at \(J_1(r)=0\) with \(z=r^2\) yield
\[
\begin{aligned}
J_2/J_0&=-1,& J_3/J_0&=-4/r,\\
J_4/J_0&=(z-24)/r^2,& J_5/J_0&=12(z-16)/r^3,\\
J_6/J_0&=-(z^2-144z+1920)/r^4,& J_7/J_0&=-24(z^2-80z+960)/r^5,
\end{aligned}
\]
where at \(a\) only the first two relations are needed. At \(b\), using \(25<z<64\), both
monic quadratics are negative at both endpoints and hence throughout the interval by
convexity. Therefore each of the two disks has exactly two independent eigenmodes at the
threshold eigenvalue.

Applying the bilinear Green identity against the two fixed entire solutions
\(\varphi_\pm=J_1(r)e^{\pm i\theta}\) gives \(\int_{\partial D_N}\varphi_\pm\partial_\nu
u_N\,ds=0\). The pulled-back normal derivative density converges weakly in \(H^{-1/2}\),
as seen by testing against a fixed lift and noting that both the gradient and mass
coefficients converge uniformly. By (19), the pulled-back boundary trace of
\(\varphi_\pm/\epsilon\) converges strongly in \(H^{1/2}\) to
\(r_0J'_1(r_0)f(\theta)e^{\pm i\theta}\), where \(f=h\) or \(l\). The tangential
displacement makes no contribution because \(J_1(r_0)=0\). Passing to the limit yields
\[
\begin{pmatrix}f_{-2}&f_0\\ f_0&f_2\end{pmatrix}\binom{c_+}{c_-}=0,
\]
where rows and columns are both ordered with the positive sign first. The determinant is
\(|f_2|^2>0\), since \(f_0=0\) and \(f\) is real. This contradicts nontriviality of the
limit. Thus neither central domain has an interior resonance for sufficiently large
parameters. Because each microdisk has first Dirichlet eigenvalue \(j_{0,1}^2/\rho^2>1\),
taking the direct sum over the finite disjoint union shows that both complete sound-soft
obstacles are free of interior resonances. This property is a consequence of the
construction and is never assumed a priori in the direct problem or in the counterexample
proof.

One can also directly extract the splitting coefficients of the two eigenvalues of the
central domain near the threshold. Min-max comparison ensures that there are exactly two
eigenvalues \(\Lambda_N=1+O(\epsilon)\) near the threshold. Along a subsequence, let
\((1-\Lambda_N)/\epsilon\to d\). The right-hand side of the bilinear Green identity
remains the boundary pairing, whereas the left-hand side is replaced by
\((1-\Lambda_N)\int_{D_N}\varphi_\pm u_N\). Direct differentiation of \((r^2
J_1'^2+(r^2-1)J_1^2)/2\) via Bessel's equation yields \(rJ_1^2\). Dividing by
\(\epsilon\pi r_0^2 J_1'(r_0)^2\) and passing to the limit therefore gives
\[
d\begin{pmatrix}0&1\\1&0\end{pmatrix}c
=2\begin{pmatrix}f_{-2}&f_0\\f_0&f_2\end{pmatrix}c,
\]
whence \(d=\pm2|f_2|\). Because two orthonormal eigenfunction sequences remain orthogonal
in the subsequential limit, they cannot select the same eigenspace line. Since \(|f_2|\)
is independent of the phase, the two eigenvalues ordered by magnitude are \(1\pm
2|f_2|\epsilon+o(\epsilon)\). Prior to fixing the prototype unit, no claim is made that
the spectral gap is uniform across all \(N\).

\subsection{Exact multiplicity two in the shell}

On the unperturbed annulus, the radial transformation \(u\mapsto\sqrt r\,u\) produces the
one-dimensional potential \((n^2-1/4)/r^2\). The first eigenvalue in angular order 1
equals 1, the first eigenvalue in every higher angular order is strictly greater than 1,
and the first eigenvalue in angular order 0 is strictly less than 1. Testing angular order
1 with a sine function gives \(\pi^2/(b-a)^2\ge1-3/(4a^2)\). The bound \(a>2\) follows
immediately from the alternating power series for \(J_1\). The second eigenvalue in
angular order 0 is at least \(4\pi^2/(b-a)^2-1/(4a^2)>1\), so the unperturbed annulus
satisfies \(\lambda_2=\lambda_3=1\) with strict spectral gaps on both sides. The map
\(P_g\) induces a \(C^1\) small deformation of the shell for which the ratio of the
pulled-back Rayleigh quotient to the original one tends uniformly to 1, so by the min-max
principle the first eigenvalue remains strictly below 1 and the fourth eigenvalue remains
strictly above 1. The two linearly independent real modes from Section~4 then force the
middle two eigenvalues to be identically 1. This argument requires only that the
perturbation of the two nodal boundaries be sufficiently small, and it applies equally to
the original scaling.

\section{The unique incident direction and the kernel on measures}

Fix any pair of sound-soft obstacles obtained in Section~6. For the smaller obstacle,
denote the total field by \(U\), the scattered field by \(s\), its full boundary by
\(\Gamma\), and the normal derivative of \(U\) directed from the obstacle into the
exterior by \(q\). Write
\[
 S_\Gamma f(X)=\int_\Gamma G(X,Y) f(Y)\,ds_Y .
\]
 In this section alone, we extend the direct problem linearly to entire incident waves generated by a finite complex measure \(\mu\) via
\[
{\cal H}\mu(X)=\int_{S^1} e^{i\omega\cdot X}\,d\mu(\omega),
\]
and denote the difference between the far-field patterns of the two obstacles by \({\cal
R}\mu\). This extension serves solely to analyze the fixed pair of obstacles and adds no
extra measurements to the original inverse problem. If \({\cal R}\mu=0\), then by
Rellich's lemma and connectedness of the exterior, the restriction of the total field of
the smaller obstacle to the shell is a Dirichlet eigenfunction. This restriction map is
injective on the kernel. Indeed, if the total field vanishes in the shell, unique
continuation implies that it vanishes throughout the exterior of the smaller obstacle,
making \({\cal H}\mu\) an entire regular outgoing solution and hence identically zero. On
circles of sufficiently small positive radius, the circular Fourier coefficients equal
\(i^n J_n(r)\) times the Fourier coefficient of order \(n\) of the measure. Since for each
fixed order \(J_n\) does not vanish identically, every Fourier coefficient of the measure
vanishes, and the density of trigonometric polynomials gives \(\mu=0\). By Section~6, it
follows that \(\dim_{\mathbb C}\ker{\cal R}\le2\).

Let \(dm=d\theta/(2\pi)\), which is merely our normalization convention for angular averaging. Define
\begin{equation}
\psi(\omega)=\frac i2\int_\Gamma e^{-i\omega\cdot Y}\overline{q(Y)}\,ds_Y,\qquad
\mu_*=\delta_{-e_x}+\psi\,dm.
\end{equation}
Using \(s=-S_\Gamma q\) and \(G-\overline G=iJ_0/2\), we have
\[
\overline U={\cal H}\mu_*-S_\Gamma\overline q,
\]
where the second term on the right-hand side is an outgoing wave, and the left-hand side
vanishes on the boundaries of all shared microdisks as well as on both central nodal
boundaries. Consequently, \(\mu_*\) and \(\delta_{e_x}\) both belong to the kernel, and
since their atomic parts are supported at distinct directions, they are linearly
independent. For the normalization of the introduction, the outgoing expansion of \(G\)
gives
\[
 F_-(\omega)=-\frac{i\gamma}{4}\int_\Gamma e^{-i\omega\cdot Y}q(Y)\,ds_Y,\qquad
 \psi(\omega)=\frac{2}{\overline\gamma}\overline{F_-(-\omega)} .
\]
 If \(\psi=0\), then \(\overline s\) is simultaneously outgoing and incoming, so the two
radiation conditions together with Rellich's lemma imply \(s=0\), contradicting the
homogeneous Dirichlet boundary condition for a unit-modulus incident wave. Thus
\begin{equation}
\ker{\cal R}=\operatorname{span}_{\mathbb C}\{\delta_{e_x},\mu_*\},\qquad
\ker{\cal R}\cap L^2(dm)=\{0\},
\end{equation}
and the only unit-direction Dirac atom lying in the kernel is \(\delta_{e_x}\), whereas
the antipodal atom by itself does not lie in the kernel. If one further requires that
\(e^{i\theta}\mu\) also belong to the kernel, comparing the two atomic parts forces
\(b(e^{i\theta}+1)\psi(\theta)=0\) almost everywhere, where \(b\) is the coefficient of
\(\mu_*\). Hence \(b=0\). Multiplying by further angular factors does not shrink this
one-dimensional line any further.

The direction \(e_x\) is a simple zero of the far-field pattern difference as a function
of the incident angle. Here we fix the geometry first and differentiate the incident
boundary data on compact sets, rather than differentiating Dirac atoms in the total
variation norm of measures. The angular derivative of the incident wave is \(iX_2p\), and
the exterior Dirichlet solutions for both obstacles depend boundedly and linearly on the
boundary trace data. If the full-aperture far-field pattern difference for this
differentiated input also vanished, the resulting total field for the smaller obstacle
would coincide inside the shell with a linear combination of \(U,\overline U\). By unique
continuation to the entire exterior of the smaller obstacle, the right-hand side would
remain bounded at infinity whereas the left-hand side grows unboundedly along \(X_1=0\), a
contradiction. This argument uses the angular derivative only to describe the zero. The
construction uses data at just one incident direction and one wavenumber. This completes
the proof of Theorem~\ref{thm:strong}.

\section{Finiteness and arbitrarily large families of obstacles}

\subsection{A finite bound for each fixed pattern}\label{sec:count}
We first give a bound that allows the number of components of the
unknown obstacle to vary. In this subsection we keep \(k_0,d_0\)
arbitrary. For a bounded open set \(Y\) let \(N_{\le k_0^2}(Y)\) count
Dirichlet eigenvalues up to and including \(k_0^2\), with multiplicity,
using the form domain \(H^1_0(Y)\). Set the count of the empty set to
zero. Compactness follows by zero extension to a containing ball.

Let \(T\) be a nonempty finite set of distinct obstacles realizing
the same far-field pattern. Denote by \(G_T\) the unbounded component of
the complement of \(\bigcup_{D\in T}\overline D\). Put
\[
 H_T=\mathbb R^2\setminus G_T,\quad X_T=\operatorname{int}H_T,\quad
 I_T=\bigcap_{D\in T}\overline D,\quad Y_T=X_T\setminus I_T .
\]
Write \(B_T\) for the union of the Jordan domains that occur as
complete components of every member of \(T\).

\begin{proposition}\label{prop:count}
For every such family,
\[
 3\left\lceil\log_2 |T|\right\rceil
 \le N_{\le k_0^2}(Y_T)
 \le N_{\le k_0^2}(X_T)-N_{\le k_0^2}(B_T).
\]
\end{proposition}

\begin{proof}
The low-eigenvalue subspaces of disjoint open subdomains of \(X_T\)
extend by zero to a direct sum in \(H^1_0(X_T)\). The Rayleigh quotient
of the sum is bounded by the largest quotient of the summands. Applying
this to \(Y_T,B_T\) gives the second inequality.

Consider a nonempty subfamily \(S\subset T\). We have
\(H_S\subseteq H_T\), \(I_S\supseteq I_T\), and \(Y_S\subseteq Y_T\).
Each \(H_S\) is the closure of its interior. Indeed, every boundary point
lies on the boundary of at least one member, whose interior lies in
\(H_S\). By Rellich's lemma and unique continuation, all the total fields
for members of \(S\) agree on \(G_S\). Denote this field by \(U_S\).
It extends continuously with value zero to \(\partial G_S\), since at
each point there is a member with zero boundary trace there.

If \(H_S\ne H_T\), take any connected component \(Q\) of the nonempty
open set \(G_S\cap X_T\). Then \(Q\subseteq Y_T\), \(Q\cap Y_S=\varnothing\),
and \(U_S\) vanishes on \(\partial Q\). In fact
\(\partial Q\subseteq\partial G_S\cup\partial G_T\). On the part of
\(\partial G_T\) inside \(G_S\) use agreement with \(U_T\) from \(G_T\).
Both real phases belong to \(H^1_0(Q)\). To see this without any
regularity assumption on the corners of \(Q\), restrict a single
member's field, which has finite local energy up to its own smooth
walls. For either real phase \(u\), the truncations
\(\operatorname{sgn}(u)(|u|-\delta)_+\) have compact support in \(Q\)
and converge to \(u\) in \(H^1(Q)\) as \(\delta\downarrow0\).
As in Section~4 the two phases are independent, by unique continuation
on \(G_S\) and the plane wave at infinity. Since the first Dirichlet
eigenvalue on a connected open set is simple, \(N_{\le k_0^2}(Q)\ge3\).
Consequently the count on \(Y_S\) is at least three smaller than on \(Y_T\).

We now split every family with \(|T|>1\) into two nonempty subfamilies.
There is a component \(C\) not common to all members with an open arc
exposed to \(G_T\). Indeed, the complement of \(\overline{B_T}\) is
connected. Join a distant point there to an interior point of a
noncommon component, avoiding the finitely many intersection points of
distinct boundaries. Two distinct regular analytic Jordan curves have
only finitely many intersections, since accumulation would imply local
and then global coincidence. At first contact with the union of the
closures we thus meet a single boundary, possibly repeated as a whole.
A sufficiently small disk at the contact point misses every other
distinct closed component. Its exterior side meets \(G_T\).

Let \(T_+\) contain the members with component \(C\) and let
\(T_-=T\setminus T_+\). The small disk belongs to \(G_{T_-}\), so
\(H_{T_-}\ne H_T\). If \(H_{T_+}\ne H_T\), the preceding argument applies
to both children. If \(H_{T_+}=H_T\), a thin connected exterior collar
of \(\partial C\) avoids every closed obstacle in \(T_+\) and meets
\(G_{T_+}\). This collar therefore lies in \(G_T\), and
\(\overline C\) is an isolated component of \(H_T\). Choose the component
\(Q\) of \(G_{T_-}\cap X_T\) meeting the interior side of the small disk.
Then \(Q\subseteq C\subseteq I_{T_+}\), so this same three-dimensional
lower bound also applies in \(Y_T\setminus Y_{T_+}\).

Each step in this binary subdivision decreases the spectral count by
at least three along either branch. Its leaves are singletons. A tree of
depth \(h\) has at most \(2^h\) leaves, proving the first inequality.
\end{proof}

To pass from finite subfamilies to all candidates for a fixed pattern,
choose one realizing obstacle and a ball \(B_R\) containing its closure
such that its scattered field has modulus less than \(1/2\) for
\(|x|\ge R\). If the closure of another candidate reached that region,
a point of maximum radius would lie on its boundary. The open outward
ray from that point lies in the common unbounded exterior. Equality
along the ray and continuity would force the reference field to vanish
at the point, contradicting the unit modulus of the incident wave.
Every \(X_T\) is therefore contained in \(B_R\). The bound
\(|T|\le 2^{\lfloor N_{\le k_0^2}(B_R)/3\rfloor}\) holds uniformly over
all finite subfamilies, proving finiteness for this pattern. We now
return to \(k=1\) and construct large families for varying patterns.

\subsection{Perturbing the incident field of one configuration}

First fix the balls and constants of Section~3. Using (18), select a sufficiently large
finite \(N_0\) so that \(\|v_{\rm free}(p)-v_0\|_{\mathcal V}<\delta/2\), the two
contraction inequalities following (12) hold strictly, and both the nonresonance of the
central domains and the shell spectral gap of Section~6 are already in force. We refer to
the central core together with the selected finite disk array collectively as a unit, and
denote the number of components of either obstacle choice in the unit by
\(m_0=1+n_{N_0}\). Choose a fixed \(L_0\) large enough that the \(1/4\) neighborhoods of
all disks as well as \(\overline B_{5A}\) are compactly contained in \(B_{L_0/2}\). Let
\({\cal V}_0\) be the \(L^2\) closed subspace of regular Helmholtz solutions on
\(B_{L_0}\). For any \(f\) in this subspace close to \(p\), replace the free term in (12)
by
\[
(f|_{B_{4A}}+K_{N_0}f)/\lambda,
\]
while keeping the return operator \(T_g\) unchanged. Interior elliptic estimates yield
\(D_f\le C_{L_0}\|f\|_{{\cal V}_0}\), so the original contraction remains uniformly valid
on a small closed ball around \(p\). The resulting solution pair \(g(f),v_*(f)\) is
Lipschitz continuous on this ball, which follows from the uniform contraction factor being
strictly less than one together with the bounded linear dependence on \(f\). Each solution
produces two real-analytic nodal boundaries. Denote the total outgoing scattered
correction by \(s[f]\), defined by
\[
s[f]=\lambda s_{g(f)}[v_*(f)]+
W_{N_0}[f+\lambda s_{g(f)}[v_*(f)]],
\]
which does not require extending \(f\) to the whole plane. This field is outgoing outside
the smaller obstacle of the unit, and \(f+s[f]\) vanishes identically on all shared disk
boundaries and on both candidate central nodal boundaries within the domain of definition
of the input. For \(|X|\ge 2L_0\) we have
\begin{equation}
|s[f](X)|\le C|X|^{-1/2},\qquad
|s[f](X)-s[\widehat f](X)|\le
C |X|^{-1/2}\|f-\widehat f\|_{{\cal V}_0},
\end{equation}
where the first term in the decomposition is controlled by (1)--(2) and the shape
derivative bounds, and the second term is controlled by the bounded density-solution
operator of the fixed disk array together with far-field kernel estimates. Both terms
satisfy the two estimates in (23), with constants that may depend on the fixed unit while
remaining independent of the number of copies and their spacing.

\subsection{Multiple scattering between separated copies}

For an integer \(q\ge1\), set \(c_i=iD e_y,\ 1\le i\le q,\ e_y=(0,1)\), where \(i\) is the
integer index. Because the unit centers are arrayed perpendicular to the incident
direction, the original plane wave in each local coordinate system equals \(p\) without
phase shift. On the product closed ball in \({\cal V}_0^q\) equipped with the maximum
norm, we solve
\begin{equation}
f_i(X)=p(X)+\sum_{j\ne i}s[f_j](X+c_i-c_j),\qquad X\in B_{L_0},
\end{equation}
taking \(D>4L_0\). By (23) and \(\sum_{l=1}^q l^{-1/2}\le2\sqrt q\), both the norm of the
right-hand side minus \(p\) and its Lipschitz constant are bounded by \(C'\sqrt{q/D}\).
Here one may take \(C'=8\sqrt{\pi/3}\,L_0 C\) because each inter-unit distance occurs at
most twice and \(|X+c_i-c_j|\ge3D|i-j|/4\). Fixing \(q\) first and then choosing a
sufficiently large finite separation \(D\) yields a unique fixed point. Consequently, the
global field
\[
p(X)+\sum_j s[f_j](X-c_j)
\]
vanishes simultaneously on the boundaries of all shared microdisks and on all \(2q\)
candidate central nodal boundaries. Choosing either the inner or the outer central nodal
boundary independently in each unit produces the exact same outgoing far-field pattern.
This family therefore contains at least \(2^q\) distinct admissible sound-soft obstacles,
each having \(qm_0\) connected components. Shrinking the \(f\) neighborhood if necessary
preserves the nonresonance of every central domain, since the fixed unit in Section~6 has
a strict spectral gap and the Rayleigh quotients vary continuously under small \(C^1\)
deformations. Each shell continues to satisfy \(\lambda_1<1<\lambda_4\), and the two real
phases of the single global total field force \(\lambda_2=\lambda_3=1\).

Let \(T\) consist solely of the \(2^q\) members constructed above. In the notation of
Section~\ref{sec:count}, \(X_T\) is the open obstacle obtained by selecting the outer
nodal boundary in every unit, since this maximal member belongs to the family and has a
connected exterior. The intersection of the closures of all members equals the closed
obstacle obtained by selecting the inner nodal boundary in every unit. Consequently, the
difference region \(Y_T\) is the disjoint union of exactly \(q\) shells, and counting
eigenvalues with multiplicity gives
\begin{equation}
N_{\le1}(Y_T)=3q,\qquad
\log_2|T|=N_{\le1}(Y_T)/3,
\end{equation}
which provides an example achieving equality in the spectral counting coefficient of
Proposition~\ref{prop:count}. We do not assert that no other obstacles outside these
\(2^q\) members can share this far-field pattern. The finiteness theorem of
Section~\ref{sec:count} applies to each fixed scattering dataset, whereas the common
far-field pattern of the family obtained from (24) may vary with \(q\). This proves
Theorem~\ref{thm:number}.

\subsection{Sharpness and pairs that are not nested}

Equation (25) counts eigenvalues strictly on the true difference domain. The looser index
\(P_T=N_{\le1}(X_T)-N_{\le1}(B_T)\) equals \(9q\) in the present construction. Inside the
unperturbed disk of radius \(b\), angular order 0 contributes two dimensions to the
spectrum below 1 because \(J'_0=-J_1\) and the values of \(J_0\) at \(0,a,b\) have signs
positive, negative, and positive in succession, giving one root in each of the two
monotone intervals. The first root in angular order 1 contributes two dimensions. For
angular orders \(n\ge2\), the second radial eigenvalue is strictly greater than 1, which
is the second radial eigenvalue of angular order 1. The recurrence relations in
Section~6.2 yield \(J_2(b),J_3(b)<0,\ J_4(b)>0\), and since the Bessel functions are
positive near the origin and have simple positive zeros, angular orders 2 and 3 each have
one root below the radius while angular order 4 has none, and higher angular orders are
excluded by angular potential comparison. The unperturbed outer disk therefore has an
eight-dimensional spectrum strictly below 1. After the two-mode splitting of the central
domain, each outer core acquires a nine-dimensional spectrum less than or equal to 1,
which persists under the small multi-unit perturbation, while none of the shared
microdisks has any spectrum less than or equal to 1.

For any two distinct members of the family, taking the larger of the two choices in each
unit produces another member of the family whose exterior coincides with the common
exterior of the two members and is therefore connected. Selecting any unit in which the
two members differ and restricting the total field of a kernel measure from the member
that chooses the inner boundary in that unit to the corresponding shell yields the same
injectivity as in Section~7. Because all members share the same far-field pattern \(F\)
for the given incident direction, the function \(\psi\) in (21) is also identical across
the family. The conjugated total fields agree on the common exterior and thus produce the
exact same kernel measure \(\mu_*\). Consequently, every pair of distinct members has the
exact same two-dimensional measure kernel (22) and exhibits a simple collision exclusively
at the single prescribed incident direction. This argument does not require one of the two
members to be contained in the other.

\section{Local synthesis without amplitude normalization}

This section does not require the nonresonance corollaries derived from (19). For any
target \(v\in\mathcal V\) and any prescribed positive error tolerance \(\delta\), we first
choose a fixed trigonometric polynomial \(D(\theta)\) so that
\[
p(X)+\int D(\theta)e^{-ie(\theta)\cdot X}\,dm(\theta)
\]
approximates \(v\) in \(\mathcal V\) within half the prescribed tolerance. Indeed, the
angular Fourier projections of \(v-p\) converge in \(L^2\) on the ball, the radial
ordinary differential equation together with regularity at the origin forces each angular
Fourier mode to be a constant multiple of \(J_{|n|}\), and the angular integral via the
Jacobi--Anger expansion reproduces a nonzero multiple of that regular mode on each Fourier
mode. In particular, for \(v=v_0\) one may take \(D=i e^{i\theta}-\sum_{|n|\le
m}e^{in(\theta-\pi)}\) with \(m\) sufficiently large.

Retaining \(R=N^{3/2},\ \beta=N^{-1/4}\), we instead choose a fixed
\(M>2\|D\|_\infty/|\gamma|\) strictly greater than 1. Keeping
\(\rho=\exp[-\pi/(6M\beta)]\), we set
\[
c=i e^{-iR}/\gamma,\qquad
h_j=2+(2/M)\Re(cD(\theta_j)e^{-iR\cos\theta_j}),
\]
so that \(h_j\in[1,3]\), which still allows us to select a subset of equal-radius disks via (16). Expanding the product gives
\[
Mh_j e^{iR\cos\theta_j}=2M e^{iR\cos\theta_j}+
\overline{cD(\theta_j)} e^{2iR\cos\theta_j}+cD(\theta_j),
\]
and the oscillatory bound (15) remains uniformly valid for amplitudes whose phase depends
on \(N\) without changing the norm. Since \(-i\gamma e^{iR}c=1\), the errors following
(17) tend to zero for fixed \(M\). Thus the actual field \(p+K_Np\) generated by the unit
plane-wave incidence alone achieves the prescribed approximation error, while the central
return operator and its shape derivative are \(O_M(R^{-1/2})\). When the target is
\(v_0\), the same contraction argument applies directly with \(\lambda=1\). This variant
demonstrates that the normalization factor can be removed altogether, achieving the target
local field without introducing any auxiliary external sources.

\section*{Formalization and use of computational tools}
\addcontentsline{toc}{section}{Formalization and use of computational tools}
The Lean~4 development is available in the
\href{https://github.com/holdonyb/fpw-two-walls/tree/v1.1.0/lean}{versioned proof repository}.
In the namespace \texttt{TwoWallsTest}, the declaration
\texttt{matched\_local} proves \texttt{answer}. It supplies, for every
positive wavenumber and every unit incident direction, distinct admissible
obstacles with proper inclusion of the open sets and their closures, a
common scattered field on the respective exteriors and a common far-field
pattern. The declaration \texttt{rejected\_local} deduces failure of the
corresponding uniqueness assertion. The formalization concerns the main
nonuniqueness result. The additional spectral and counting conclusions
in this paper are proved analytically here.

Generative AI tools, including OpenAI's ChatGPT and Codex, were used
extensively in exploring the problem, developing and checking arguments,
preparing the Lean formalization and drafting the manuscript.
Google Gemini on Vertex AI also assisted with language editing.
The author takes responsibility for the content of the paper.

\phantomsection

\end{document}